\documentclass[11pt]{article}
\usepackage[letterpaper,margin=0.9in]{geometry}
\usepackage[T1]{fontenc}
\usepackage{lmodern,microtype}
\usepackage{amsmath,amssymb,amsthm,mathtools}
\usepackage{enumitem}
\usepackage{xcolor}
\usepackage{hyperref}
\hypersetup{colorlinks=true,linkcolor=blue!55!black,citecolor=blue!55!black,urlcolor=blue!55!black,pdftitle={Random groups and cocompact actions on buildings}}
\setlist[enumerate]{leftmargin=*,itemsep=1pt,topsep=3pt}
\newtheorem{theorem}{Theorem}
\newtheorem{proposition}{Proposition}
\newtheorem{lemma}{Lemma}
\newtheorem{corollary}{Corollary}
\theoremstyle{definition}

\theoremstyle{remark}

\DeclareMathOperator{\Confdim}{Confdim}

\DeclareMathOperator{\cdim}{cd}
\DeclareMathOperator{\vcd}{vcd}
\DeclareMathOperator{\Lk}{Lk}
\DeclareMathOperator{\GL}{GL}
\DeclareMathOperator{\PGL}{PGL}
\newcommand{\Z}{\mathbb Z}

\newcommand{\Hyp}{\mathbb H}
\newcommand{\Prob}{\mathbb P}

\newcommand{\bdry}{\partial_\infty}
\title{Random groups and cocompact actions on buildings}
\author{Olga Kharlampovich and Alina Vdovina}
\date{}
\begin{document}
\maketitle
\begin{abstract}
We study actions of random groups on hyperbolic and Euclidean buildings and products of trees. In the cyclically reduced density model, we prove that for $0<d<1/4$ no finite-index subgroup acts properly and cocompactly on a thick, locally finite hyperbolic building with compact triangular chambers, with overwhelming probability. We also treat the ordinary few-relator model and answer Dahmani--Guirardel--Przytycki's Question~1.7 negatively for $0<d<1/6$ in the freely reduced model: with overwhelming probability a finite-index subgroup maps onto $F_2$ and hence fails property $FA$.
\end{abstract}

\section{Introduction}\label{sec:models}

The problem of which groups act freely and cocompactly on buildings is closely related to their presentations and large-scale geometry. For examples of lattices on hyperbolic buildings see \cite{KV10,NVT18,Vdo02}; for products of trees and higher dimensional cube complexes see \cite{KV21,RSV19}. Bourdon's work \cite{Bou97,Bou00,BP99} provides powerful boundary invariants for Fuchsian buildings. Here we consider random groups, and seek conclusions which are uniform over the target buildings, even when their local parameters vary with relator length.

Fix $m\geq2$, put $q=2m-1$, and for a density $0<d<1$ set
\[
 N_\ell=\lfloor q^{d\ell}\rfloor,\qquad
 G_\ell=\langle a_1,\ldots,a_m\mid R_\ell\rangle.
\]
The relators form an ordered independent uniform sample of $N_\ell$ words of length $\ell$. We write $G_\ell^{\mathrm{cyc}}$ when the words are cyclically reduced, and $G_\ell^{\mathrm{red}}$ when they are freely reduced. With overwhelming probability (w.o.p., also written a.a.s.) means that the probability tends to one as $\ell\to\infty$ through all positive integers, with the stated parameters fixed. We always specify any other limiting convention.

A geometric hyperbolic building of dimension $n$ has apartments isometric to $\Hyp^n$, tiled by compact hyperbolic Coxeter polytopes, with curvature normalized to $-1$. In a Euclidean building the apartments are Euclidean Coxeter complexes. Actions on buildings are by cellular building automorphisms, hence by isometries of their geometric metrics. A discrete group $G$ acts \emph{geometrically} on a metric space $X$ if it acts by isometries, properly (for every compact $K\subset X$, the set $\{g\in G:gK\cap K\ne\varnothing\}$ is finite), and cocompactly (the quotient $G\backslash X$ is compact). A building is \emph{thick} if each panel (a codimension-one face of a chamber) belongs to at least three chambers. General Davis realizations of abstract buildings are considered separately. We write $\Confdim$ for Ahlfors-regular conformal dimension, the infimum of Hausdorff dimensions of Ahlfors-regular metrics in the quasisymmetric gauge of a visual boundary metric. It is invariant under quasi-isometry of proper hyperbolic spaces with geometric actions and is no smaller than ordinary conformal dimension.

\begin{theorem}\label{thm:random}
For fixed $m\geq2$ and $0<d<1/4$, w.o.p. no finite-index subgroup of $G_\ell^{\mathrm{cyc}}$ admits a proper cocompact cellular action on a thick, locally finite hyperbolic building with compact triangular chambers. The conclusion is simultaneous over all subgroup indices, Coxeter types and thickness parameters.
\end{theorem}

Our proof uses Frost's lower bound for conformal dimension \cite{Frost}, Ollivier's sharp isoperimetric inequality \cite{Oll07}, and Xie's rigidity theorem \cite{Xie06}. The quantitative thickness and displacement estimates, together with the counting of marked presentations, are the main ingredients developed below. The finite-language argument is motivated by the methods of Dahmani--Guirardel--Przytycki and Munro \cite{DGP,Munro}. In contrast to an argument using failure of property $(T)$, the proof of Theorem~\ref{thm:random} does not require any non-$(T)$ theorem. In particular, it is independent of Ashcroft's claimed failure of property $(T)$ at densities below $1/4$ \cite[Theorem~A]{Ashcroft}. There is a gap in the wall-crossing argument of \cite[Remark~2.23]{Ashcroft}: disjoint projected cutsets need not give non-transverse walls.\footnote{For example, split the relators of $\langle x,y,z,a,b\mid xyx^{-1}y^{-1}zx^3,ab\rangle$ into $xyx^{-1}y^{-1}$, $zx^3$, $a$, $b$. Both presentations are aspherical, by eliminating generators, and the split presentation defines $\mathbb Z^2$. In the double cover of Ashcroft, the walls for the pair $a,b$ over two distinct vertices of the base graph can cross: the two corresponding parity coordinates of the deck group can be flipped independently. Their projected cutsets are distinct single vertices.} We retain the uniform geometric bound for lattices without $(T)$. It gives a second approach via the cubical actions of Ollivier--Wise \cite{OW} and Montee \cite{Mon23}, the latter at $d<3/14$ in the setting of that theorem. The threshold $1/4$ in Theorem~\ref{thm:random} concerns building actions; no theorem on failure of $(T)$ up to that density is asserted.

Cohomological dimension deals with higher-dimensional hyperbolic buildings, and flats with Euclidean buildings and products of trees. The cubical realization yields further fixed-point results. In the few-relator model a different argument uses Mackay's conformal-dimension estimate and a uniform lower gap for triangular buildings.

\begin{proposition}[Standard density-model inputs]\label{prop:inputs}
In either reduced model, for fixed $m\geq2$ and $0<d<1/2$, w.o.p. $G_\ell$ is torsion-free, non-elementary word-hyperbolic, and its standard presentation complex is aspherical, with
\[
 \cdim_{\Z}G_\ell=2,\qquad \dim_{\mathrm{top}}\bdry G_\ell=1,\qquad
 \chi(G_\ell)=1-m+N_\ell.
\]
For either model and $0<d<1$, w.o.p. $G_\ell$ has property $FA$ (every action on a simplicial tree without inversions has a fixed vertex).
\end{proposition}
For the freely reduced model see \cite[Theorems~1.2, 1.4 and~1.5]{DGP}; for the cyclically reduced convention see \cite[Definition~1.1 and Introduction]{Mon23} for the subcritical input, and \cite[Theorem~4.1]{DGP} for $FA$. The topological boundary dimension follows from \cite[Corollary~1.4]{BM}, and the Euler characteristic follows from asphericity. We use these results on a single event, prior to choosing a target.

\section{Triangular buildings and conformal dimension}\label{sec:quantitative-thickness}

The angles of a compact hyperbolic Coxeter triangle are $\pi/r_{ij}$, $1\leq i<j\leq3$, with $\sum_{i<j}1/r_{ij}<1$. In a thick locally finite building the links are finite thick generalized polygons. Their bipartite incidence graphs are biregular. Comparing panels of adjacent chambers in rank-two residues and using gallery connectedness shows that the number of chambers on a type-$i$ panel is a global constant $q_i+1$, with $q_i\geq2$ (see also \cite[Lemma~4.3]{BV}). Feit--Higman \cite{FH} implies that
\begin{equation}\label{eq:labels}
 r_{ij}\in\{2,3,4,6,8\}.
\end{equation}
In particular there are only finitely many normalized triangular chamber shapes.

\begin{proposition}\label{prop:thickness-confdim}
Let $\Delta$ be a thick locally finite hyperbolic building with compact triangular chambers admitting a geometric action. There is an absolute constant $A$ such that, writing $Q=\max_iq_i$ and $q_{\min}=\min_iq_i$,
\begin{equation}\label{eq:thickness-confdim}
 \Confdim(\bdry\Delta)\leq A\log(3Q)\leq A\log3+9A\log q_{\min}.
\end{equation}
\end{proposition}
\begin{proof}
The graph on the three panel types with edges $r_{ij}\geq3$ is connected, since two right angles are impossible. The parameters of a finite thick generalized $r$-gon, $r\ge3$, satisfy $s\leq t^3$, $t\leq s^3$ (see \cite[Introduction]{DeB}). Along a path of length at most two in the type graph this gives $Q\leq q_{\min}^9$.

Let $L_0$ be an upper bound on the diameters of the finitely many chamber shapes. For a chamber center $o$, any chamber meeting $B(o,R)$ has gallery distance at most $aR+b$ from the base chamber, with uniform constants $a,b$: take a common apartment and use the orbit quasi-isometry of the cocompact Coxeter tessellation, then take maxima over the finite list of shapes. Each chamber has at most $3Q$ gallery neighbours, so at most $C(3Q)^{aR+b+1}$ chambers meet the ball. In the Bourdon metric $\rho_o(\xi,\eta)=\exp(- (\xi\mid\eta)_o)$, the boundary points whose rays meet a single chamber at time $R$ have diameter at most $\exp(L_0/2-R)$. These sets cover the boundary. For $u>a\log(3Q)$ the sum of the $u$-th powers of their diameters tends to zero as $R\to\infty$. Thus $\dim_H(\bdry\Delta,\rho_o)\leq a\log(3Q)$. By Coornaert's Patterson--Sullivan estimates \cite[Theorem~5.4 and Proposition~7.4]{Coornaert}, the geometric action supplies an Ahlfors-regular visual metric comparable to a positive power of $\rho_o$. Rescaling the regularity exponent shows that $\rho_o$ is Ahlfors regular. It is therefore admissible for $\Confdim$, and the assertion follows with $A=a$.
\end{proof}

\begin{corollary}\label{prop:geometric}
There is a universal constant $D$ such that if $\Gamma$ acts geometrically on such a $\Delta$ and does not have property $(T)$, then $\Confdim(\bdry\Gamma)=\Confdim(\bdry\Delta)\leq D$.
\end{corollary}
\begin{proof}
For a generalized polygon of order $(s,t)$ and type in \eqref{eq:labels}, the known normalized Laplacian spectra give the bound
\[
 \lambda_1\geq1-\frac{\sqrt{s}+\sqrt{t}}{\sqrt{(s+1)(t+1)}}
 \geq1-\frac1{\sqrt{s+1}}-\frac1{\sqrt{t+1}}
\]
(see \cite[Section~4.1]{Opp15}). If all $q_i\geq16$, every link has $\lambda_1>1/2$. The Ballmann--\'Swi\k{a}tkowski criterion \cite[Corollary~1]{BS}, applied if necessary to the type-preserving subgroup, yields property $(T)$. Thus $q_{\min}\leq15$. Proposition~\ref{prop:thickness-confdim} gives $D=A\log3+9A\log15$. The orbit quasi-isometry identifies the conformal dimensions.
\end{proof}

\begin{theorem}\label{thm:exponential-thickness}
For fixed $m\geq2$, $0<d<1/2$, there exists $\kappa=\kappa(m,d)>0$ such that, w.o.p. simultaneously for every finite-index subgroup of $G_\ell^{\mathrm{cyc}}$, any geometric action on a thick locally finite triangular hyperbolic building with compact chambers requires
\begin{equation}\label{eq:exponential-thickness}
 q_{\min}\geq\exp(\kappa\ell).
\end{equation}
\end{theorem}
\begin{proof}
Frost \cite[Definition~2.1 and Theorem~1.1]{Frost} proves $\Confdim(\bdry G_\ell^{\mathrm{cyc}})\geq c(m,d)\ell$ w.o.p.; the ordinary conformal-dimension lower bound applies to our Ahlfors-regular convention. If a finite-index subgroup $H$ acts geometrically on $\Delta$, then $\Delta,H,G_\ell^{\mathrm{cyc}}$ are quasi-isometric. Hence on this event
\[
 c\ell\leq\Confdim(\bdry\Delta)\leq A\log3+9A\log q_{\min}.
\]
For large $\ell$ take $\kappa=c/(18A)$. No union bound over subgroups or targets is needed.
\end{proof}

\begin{corollary}\label{cor:subexponential-thickness}
Under the hypotheses of Theorem~\ref{thm:exponential-thickness}, let $f(\ell)=o(\ell)$ be nonnegative. W.o.p. no finite-index subgroup acts geometrically on any such triangular building with some $q_i\leq e^{f(\ell)}$.
\end{corollary}

\begin{corollary}\label{cor:fixed}
For any fixed locally finite geometric hyperbolic building $\Delta$ with compact chambers and $0<d<1/2$, w.o.p. no finite-index subgroup of $G_\ell^{\mathrm{cyc}}$ acts geometrically on $\Delta$.
\end{corollary}
\begin{proof}
If $\Delta$ admits a geometric action by some group, its boundary has finite Ahlfors-regular conformal dimension by \cite{Coornaert}. A hypothetical action would force this fixed number to equal $\Confdim(\bdry G_\ell^{\mathrm{cyc}})\geq c\ell$, which is impossible for large $\ell$.
\end{proof}

\section{A uniform bound on marked displacement in hyperbolic targets}
\label{quarter:sec-displacement}

Write $L=\ell$ and $s_i=a_i$ in this section and the next. We use a finite-language argument inspired by \cite{DGP,Munro}. Our convention for a geodesic $\delta$-hyperbolic space is
\begin{equation}\label{quarter:gp}
 (u\mid w)_x\geq
 \min\{(u\mid v)_x,(v\mid w)_x\}-\delta
\end{equation}
for all four points.  Changing to another standard convention only
changes the absolute constants below.

\begin{theorem}\label{quarter:displacement}
Fix $m\geq2$ and $0<d<1/2$, and put $q=2m-1$.
Let $G_L=\langle s_1,\ldots,s_m\mid R_L\rangle$, where $R_L$
consists of $\lfloor q^{dL}\rfloor$ independent uniform freely reduced
words of length $L$, or independent uniform cyclically reduced words
of length $L$.  There are constants $C=C(m,d)$ and $D=D(m,d)$ such
that, with probability tending to one, simultaneously for every
$\delta>0$, every geodesic $\delta$-hyperbolic space $X$, and every
isometric action $G_L\curvearrowright X$, there exists $x\in X$
such that
\begin{equation}\label{quarter:displacement-bound}
 \max_{1\leq i\leq m}d_X(x,s_i x)
 \leq C\delta(L+1)^D.
\end{equation}
The event is independent of the target and action.
\end{theorem}

The polynomial dependence on $L$ is what is needed below; normalized CAT$(-1)$ spaces have an absolute hyperbolicity constant.

\subsection{A finite family of languages and an all-length hitting event}

Choose an odd integer $B\geq3$, depending only on $m,d$, so large that,
with
\begin{equation}\label{quarter:block-parameters}
 n=mq^{B-1},\qquad k=\frac n{12},\qquad
 \mu=k^{1/B},
\end{equation}
one has $n>12$ and
\begin{equation}\label{quarter:entropy-choice}
 \mu>q^{1-d/2}.
\end{equation}
This is possible because $\mu\longrightarrow q$ as $B\longrightarrow
\infty$ through odd integers.  Let $\mathcal W$ be the set of all
freely reduced words of length $B$ in the original alphabet.  Thus
$|\mathcal W|=2n$, and inversion partitions $\mathcal W$ into $n$
pairs.

Consider the following finite family $\mathcal A$ of automata.
An automaton has a nonempty state set $U\subseteq\mathcal W$ and a
prescribed first block $w_0\in U$.  A transition $u\to v$ is labelled
by $v$, and is allowed only when the last original letter of $u$ is
not the inverse of the first original letter of $v$.  Each state has
at least $k$ outgoing transitions.  An accepted word consists of the
initial block $w_0$ followed by the labels of a path of any finite
length starting at $w_0$.  Let $\mathcal L_A$ denote its language.
There are only finitely many possibilities, since $\mathcal W$ is
fixed.  Every accepted word is freely reduced in the original
alphabet, and for every integer $j\geq1$,
\begin{equation}\label{quarter:language-count}
 \bigl|\mathcal L_A\cap\mathcal W_{jB}\bigr|\geq k^{j-1},
\end{equation}
where $\mathcal W_t$ denotes the original freely reduced words of
length $t$.  Indeed, fixed block length and absence of cancellation
make different block strings different original words.

\begin{lemma}\label{quarter:hitting}
With probability tending to one, every $\mathcal L_A$, $A\in\mathcal
A$, contains the freely reduced form of the product of one defining
relator and the inverse of another, of length at most $2L$.
\end{lemma}

\begin{proof}
Choose $P=P_L\in\{2,\ldots,B+1\}$ with $P\equiv L\pmod B$, and
put $K=L-P$.  For all sufficiently large $L$, $K>0$ and $J=2K/B$
is a positive integer.  Divide the independent sample into
$\lfloor |R_L|/2\rfloor$ disjoint ordered pairs.

For every freely reduced word $w$ of length $2K$, write
$w=u_1u_2^{-1}$ with $|u_1|=|u_2|=K$.  There is a freely reduced
word $v$ of length $P$ such that both $u_1v$ and $u_2v$ are cyclically
reduced.  To see this, the first letter $a$ of $v$ must avoid at most
two letters, and the last letter $b$ must avoid at most two letters.
Since the original alphabet has $2m\geq4$ letters, first choose an
allowed $a$, and then an allowed $b\ne a^{-1}$.  The word
$v=a^{P-1}b$ works.  Consequently the ordered pair
$(u_1v,u_2v)$ has freely reduced product $w$.  Choosing one such pair
for each $w$ gives an injection from the words $w$ into ordered pairs
of cyclically reduced words of length $L$.

The size of either sampling space is at most $2mq^{L-1}$.
By~\eqref{quarter:language-count}, the probability that one
independent pair has freely reduced product in $\mathcal L_A$ of
length $2K$ is therefore at least
\[
 \frac{k^{J-1}}{(2mq^{L-1})^2}
 \geq c_{m,B}\left(\frac\mu q\right)^{2L}.
\]
Here $P\leq B+1$ is bounded, so it is absorbed in $c_{m,B}>0$.
Set $\eta=2(1-\log_q\mu)<d$.  Independence of the disjoint pairs
shows that the probability of no hit is at most
\[
 \exp\bigl(-c'_{m,B}q^{(d-\eta)L}\bigr).
\]
A union bound over the fixed finite family $\mathcal A$ proves the
lemma, in both sampling models and along all integer lengths.
\end{proof}

\subsection{A shortening estimate}

For an action of the block letters, write
\[
 F(x)=\sum_{w\in\mathcal W}d(x,wx).
\]
Choose $x$ with $F(x)\leq\inf F+\delta$.  A partition of
$\mathcal W$ into short and long letters means that their
displacements are respectively at most $a$ and at least $b$, where
$0\leq a<b$.  Both classes are invariant under inversion.

\begin{lemma}\label{quarter:directions}
Assume $b\geq10^6 n\delta$, and put $\rho=b/100$.
For every point $p$ with $d(x,p)\geq2\rho$, at most $n$ long
letters $w$ satisfy
\begin{equation}\label{quarter:bad-direction}
 (p\mid wx)_x\geq\rho.
\end{equation}
\end{lemma}

\begin{proof}
Let $y\in[x,p]$ satisfy $d(x,y)=r=\rho/2$.
For each inverse-pair of block letters, choose the segments
$[x,wx]$ and $[x,w^{-1}x]$ so that $w$ maps the latter onto the
reverse of the former. These choices are possible independently
for each pair. Directly from~\eqref{quarter:gp}, if $(p\mid q)_x\geq r$, the
points at distance $r$ on $[x,p]$ and $[x,q]$ are within
$4\delta$: applying \eqref{quarter:gp} twice gives their Gromov
product at $x$ at least $r-2\delta$.

For a long letter $w$, let $I_w$ indicate
\eqref{quarter:bad-direction}; for a short letter put $I_w=0$.
If $I_w=1$, $y$ is within $4\delta$ of the point at distance $r$
from $x$ on $[x,wx]$.  If $I_{w^{-1}}=1$, $wy$ is within
$4\delta$ of the point at distance $r$ from $wx$ on that same
segment.  Since a long letter has displacement at least $b>2r$,
these observations and the triangle inequality give
\[
 d(y,wy)\leq d(x,wx)+2r
       -2r(I_w+I_{w^{-1}})+8\delta.
\]
When both indicators vanish, the triangle inequality gives the same
bound without the error, including for short letters.

Let $t$ be the number of long oriented letters satisfying
\eqref{quarter:bad-direction}.  Summing over the $n$ inverse-pairs
and then multiplying by two yields
\[
 F(y)-F(x)\leq4r(n-t)+16n\delta.
\]
If $t\geq n+1$, the right-hand side is less than $-\delta$, by
$r=b/200$ and the assumed lower bound on $b$.  This contradicts the
choice of $x$.
\end{proof}

\begin{lemma}\label{quarter:chain}
Suppose $j\geq1$ and $x_0,\ldots,x_j$ are points in a space satisfying
\eqref{quarter:gp}, consecutive distances are at least $b$, and
\[
 (x_{i-1}\mid x_{i+1})_{x_i}\leq\rho\quad(1\leq i<j),
 \qquad b>2(\rho+\delta).
\]
Then
\[
 d(x_0,x_j)\geq
 \sum_{i=1}^j d(x_{i-1},x_i)-2(j-1)(\rho+\delta)>0.
\]
\end{lemma}

\begin{proof}
Inductively one has $(x_0\mid x_{i+1})_{x_i}\leq\rho+\delta$.
For the induction step, the preceding bound gives
\[
 (x_0\mid x_{i-1})_{x_i}
 =d(x_{i-1},x_i)-(x_0\mid x_i)_{x_{i-1}}
 >\rho+\delta.
\]
If also $(x_0\mid x_{i+1})_{x_i}>\rho+\delta$, applying
\eqref{quarter:gp} at $x_i$ contradicts the assumed bound on
$(x_{i-1}\mid x_{i+1})_{x_i}$.  The initial step is immediate.
Expanding distances using these accumulated Gromov products proves
the displayed inequality.  Its right-hand side is at least
$b+(j-1)(b-2\rho-2\delta)>0$.
\end{proof}

\subsection{Proof of the displacement bound}

\begin{proof}[Proof of Theorem~\ref{quarter:displacement}]
Work on the event furnished by Lemma~\ref{quarter:hitting}, and
consider any action on a geodesic $\delta$-hyperbolic space, with
$\delta>0$.  Choose $x$ with $F(x)\leq\inf F+\delta$, and put
$M=\max_{w\in\mathcal W}d(x,wx)$.  Set
\[
 T=2L,\qquad H=100(T+1).
\]
We claim
\begin{equation}\label{quarter:block-bound}
 M\leq10^6 n\delta H^{n-1}.
\end{equation}
Suppose otherwise.  Sort the positive displacements of the $n$
unoriented block generators as
\[
 M=\ell_1\geq\cdots\geq\ell_t>0,
 \qquad t\leq n,
\]
and append $\ell_{t+1}=0$.  Let $i$ be the first index for which
$\ell_{i+1}\leq\ell_i/H$.  Put $b=\ell_i$ and $a=\ell_{i+1}$.
Every block letter has displacement either at most $a$ or at least
$b$, and
\[
 a\leq b/H,\qquad b\geq M/H^{n-1}>10^6n\delta.
\]
Let $Z\subseteq\mathcal W$ be the inverse-invariant short set,
write $z=|Z|$, and choose any long first block $w_0$.

First suppose $z\leq n/3$.  Use only long blocks as states and
allow a transition $u\to v$ when
\[
 (u^{-1}x\mid vx)_x<\rho=b/100
\]
and the original last letter of $u$ does not cancel the first letter
of $v$.  By Lemma~\ref{quarter:directions}, at least
$(2n-z)-n=n-z\geq2n/3$ long blocks pass the Gromov-product test.
A prescribed forbidden first letter removes precisely $q^{B-1}=n/m$
blocks, at most $n/2$.  Therefore every state retains at least $n/6$
transitions, and the resulting automaton belongs to $\mathcal A$.
For an accepted block word, its successive orbit points have step
lengths at least $b$ and local Gromov products less than $\rho$.
Lemma~\ref{quarter:chain} shows that every accepted word acts
nontrivially.

Now suppose $z\geq n/3$.  After the first long block $w_0$, allow
only short blocks, subject to the original-letter no-cancellation
condition.  For a first-letter class
\[
 A_c=\{v\in\mathcal W:\text{the first letter of }v\text{ is }c\},
\]
put $r_c=|Z\setminus A_c|$.  Since $Z=Z^{-1}$, one has
$|Z\setminus A_c^{-1}|=r_c$, and consequently
\begin{equation}\label{quarter:inverse-count}
 z\leq2r_c+|A_c\cap A_c^{-1}|.
\end{equation}
The intersection consists of reduced blocks beginning with $c$ and
ending with $c^{-1}$.  Fixing these two letters and counting the
possible intervening letters gives
\begin{equation}\label{quarter:prefix-count}
 |A_c\cap A_c^{-1}|\leq q^{B-2}
 =\frac{n}{mq}\leq\frac n6.
\end{equation}
Combining \eqref{quarter:inverse-count} and
\eqref{quarter:prefix-count},
\[
 r_c\geq\frac12\left(\frac n3-\frac n6\right)=\frac n{12}.
\]
This holds for every forbidden first letter, including immediately
after $w_0$, so this automaton also belongs to $\mathcal A$.
If $w_0z_1\cdots z_j$ is accepted and has at most $T$ blocks, then
\[
 d(x,w_0z_1\cdots z_jx)\geq b-ja>0,
\]
because $j<T$ and $a\leq b/[100(T+1)]$.  Thus every accepted word
of relevant length acts nontrivially in this case as well.

Both cases contradict Lemma~\ref{quarter:hitting}: the word there
has original length at most $2L$, hence at most $T$ blocks, and is
a product of defining relators, so acts trivially.  This proves
\eqref{quarter:block-bound}.

Finally, write $B=2h+1$.  For any original generator $s$, choose a
different generator $t$.  In the free group,
\[
 s=(s^B)(s^{-h}t^{h+1})(t^{-(h+1)}s^{-h}),
\]
and each factor is freely reduced of length $B$.  Consequently
$d(x,sx)\leq3M$ at the same point $x$.  From
\eqref{quarter:block-bound},
\[
 \max_i d(x,s_i x)
 \leq3\cdot10^6n\delta[100(2L+1)]^{n-1}.
\]
The block length $B$ and hence $n$ depend only on $m,d$, so this is
\eqref{quarter:displacement-bound}.
\end{proof}

\section{An independent exclusion argument below density one quarter}
\label{quarter:section}

We now use the cyclically reduced model, writing $G_L=G_L^{\mathrm{cyc}}$.

\begin{lemma}[Recovery of the marked relator set]
\label{quarter:relator-recovery}
Fix $m\ge2$ and $0<d<1/4$, put $b=2m-1$ and
$N_L=\lfloor b^{dL}\rfloor$, and sample $N_L$ independent uniform
cyclically reduced words of length $L$. With probability tending to one,
the cyclically reduced words of length $L$ that represent the identity
in the resulting marked group are exactly the cyclic conjugates of
the defining relators and their inverses. The defining relators lie
in $N_L$ distinct cyclic-conjugacy/inversion orbits.
\end{lemma}

\begin{proof}
Choose $\varepsilon>0$ such that $1-2d-\varepsilon>1/2$.
Ollivier's sharp isoperimetric inequality
\cite[Theorem~2]{Oll07} gives, with probability tending to one,
\[
 |\partial D|\ge(1-2d-\varepsilon)L|D|
\]
for every reduced van Kampen diagram $D$. This estimate holds in
the cyclically reduced sampling model as well. For completeness,
choose $d'>d$ sufficiently close to $d$, apply the estimate with
slightly smaller slack to the freely reduced model at density $d'$,
and retain the first $N_L$ cyclically reduced sampled relators.
With probability tending to one there are enough of them; they are
independent and uniform in the cyclically reduced words, and every
reduced diagram over the retained presentation is also reduced over
the larger presentation.

A least-area diagram for a cyclically reduced length-$L$ nullword
has fewer than two faces and at least one face. Thus the word is
conjugate in the free group to a defining relator or its inverse.
Two cyclically reduced conjugate words are cyclic conjugates.
Finally, if $\mathcal C_L$ is the set of cyclically reduced words
of length $L$, the probability of a pair of sampled words in the
same cyclic-conjugacy/inversion orbit is at most
\[
 \binom{N_L}{2}\frac{2L}{|\mathcal C_L|}=o(1),
\]
since $\log|\mathcal C_L|=L\log b+O(1)$ and $d<1/2$.
\end{proof}

\begin{theorem}[A marked presentation-counting obstruction]
\label{quarter:entropy}
In the model of Lemma~\ref{quarter:relator-recovery}, fix $C>0$,
let $\varepsilon_L\to0$, and let $B_L$ be nonnegative integers with
\[
 \beta:=\limsup_{L\to\infty}\frac{B_L}{N_L}<\infty,
 \qquad (3+\beta)d<1.
\]
With probability tending to one, there is no presentation
\[
 P=\langle x_1,\ldots,x_g\mid u_1,\ldots,u_F\rangle,
 \qquad
 g\le C N_L,\quad F\le(1+\varepsilon_L)N_L,\quad |u_j|\le3,
\]
together with an isomorphism $G_L\to G(P)$ under which the
canonical $m$ generators of $G_L$ are represented by words of
total length at most $B_L$ in the generators of $P$.
In particular, if $B_L=o(N_L)$, then $\beta=0$ and the numerical
condition in the counting estimate is $3d<1$. The density restriction
$d<1/4$ in the present theorem comes from the relator-recovery lemma,
not from counting with such a marking.
\end{theorem}

\begin{proof}
Write $N=N_L$, $g_{\max}=\lfloor CN\rfloor$, and
$F_{\max}=\lfloor(1+\varepsilon_L)N\rfloor$.
There are at most
\[
 M_g=1+2g+(2g)^2+(2g)^3=O((g+1)^3)
\]
words of length at most three on $g$ generators. The relators
may be encoded as an unordered multiset, so the number of candidate
presentations is at most
\[
 (g_{\max}+1)\binom{M_{g_{\max}}+F_{\max}}{F_{\max}}.
\]
Its logarithm is bounded above by
\[
 (2+o(1))N\log N=(2d+o(1))NL\log b.
\]
The number of ordered $m$-tuples of words having total length at
most $B_L$ is at most
\[
 (B_L+m+1)^{m+1}(2g_{\max}+2)^{B_L+1},
\]
whose logarithm is at most $(\beta d+o(1))NL\log b$.

Each candidate presentation and word tuple determines a homomorphism
from the fixed free group $F_m$ to $G(P)$, hence its kernel.
When the tuple realizes the required isomorphism, this is precisely
the kernel defining the marked group $G_L$. On the event of
Lemma~\ref{quarter:relator-recovery}, this kernel determines
the $N$ defining cyclic-conjugacy/inversion orbits. Therefore at
most $N!(2L)^N$ ordered samples on that event can give the same
marked group. The logarithm of this multiplicity is
$(d+o(1))NL\log b$.
Thus the number of such samples is at most
\[
 \exp\bigl(((3+\beta)d+o(1))NL\log b\bigr).
\]
The total number of ordered samples is
\[
 |\mathcal C_L|^N=\exp\bigl((1+o(1))NL\log b\bigr).
\]
Their ratio tends to zero because $(3+\beta)d<1$.
The complement of the recovery event also has probability tending
to zero, which proves the claim.
\end{proof}

\begin{lemma}[Finite extensions of triangular-building lattices]
\label{quarter:finite-extensions}
Let $G$ be torsion-free and let $H\le G$ have finite index.
If $H$ acts freely, properly and cocompactly on a thick locally finite
hyperbolic building $\Delta$ with compact triangular chambers, then
$G$ admits a free proper cocompact action on the same building.
\end{lemma}

\begin{proof}
Let $K$ be the normal core of $H$ in $G$. It acts freely and
cocompactly on $\Delta$. Every compact hyperbolic triangle is normal,
in the sense that it has an inscribed circle tangent to all its
sides. Xie's Mostow rigidity theorem
\cite[Corollary~1.3]{Xie06} therefore realizes
every automorphism $\alpha$ of $K$ by an $\alpha$-equivariant
building isomorphism that is an isometry.

The realization is unique. Indeed, the quotient of two such
realizations centralizes $K$. If an isometry $f$ centralizes $K$
and the orbit $Kx_0$ is $R$-dense, then
\[
 d(x,fx)\le 2R+d(x_0,fx_0)\qquad(x\in\Delta).
\]
It has bounded displacement, so it fixes the boundary pointwise.
Every point $x$ belongs to an apartment isometric to $\mathbb H^2$.
Choose two complete geodesics in that apartment intersecting
exactly at $x$. Their endpoints are fixed by $f$, and uniqueness
of complete geodesics between boundary points in a CAT($-1$)
space implies that $f$ preserves both geodesics. Hence $f(x)=x$.

For $g\in G$, let $\rho(g)$ be the unique isometry realizing
conjugation by $g$ on $K$. Uniqueness gives
$\rho(gh)=\rho(g)\rho(h)$. For $k\in K$, the given deck
transformation $k$ realizes conjugation by $k$, so $\rho|_K$
is the original faithful action. Thus $\ker\rho\cap K=\{1\}$,
and $\ker\rho$ injects into the finite group $G/K$.
Since $G$ is torsion-free, $\rho$ is faithful. Its image is a
finite union of cosets of the original discrete cocompact image
of $K$, so the resulting action is proper and cocompact. Properness
and torsion-freeness imply that all point stabilizers are trivial.
\end{proof}

\begin{proof}[Completion of the proof of Theorem~\ref{thm:random}]
Put $N_L=\lfloor(2m-1)^{dL}\rfloor$.
Let $k$ be the exponent supplied by Theorem~\ref{quarter:displacement},
depending only on $m,d$, and put $B_L=\lceil(L+1)^{k+1}\rceil$.
Intersect the events in Proposition~\ref{prop:inputs},
Theorems~\ref{thm:exponential-thickness} and~\ref{quarter:displacement},
and Theorem~\ref{quarter:entropy} with $C=2$ and
$\varepsilon_L=6e^{-\kappa L}$, using this choice of $B_L$.
Since $B_L=o(N_L)$, we have $\beta=0$, and the counting condition is
$3d<1$, which holds in our density range.

Suppose a finite-index subgroup acts properly and cocompactly
on such a building $\Delta$. Since $G_L$ is torsion-free, the
action is free. Lemma~\ref{quarter:finite-extensions}
then supplies a free proper cocompact action of $G_L$ itself
on $\Delta$.
Write $q_i+1$ for the number of chambers incident to a panel of
type $i$. There is a constant $\kappa=\kappa(m,d)>0$ such that
\[
 q_{\min}:=\min_iq_i\ge e^{\kappa L}
\]
on the chosen event.

Let $F,E,V$ be the numbers of two-, one-, and zero-cells of
$G_L\backslash\Delta$, respectively. Count edge--chamber
incidences with multiplicity. Every chamber has three sides and
every edge is incident to at least $q_{\min}+1$ chambers, so
\[
 (q_{\min}+1)E\le3F.
\]
The quotient one-skeleton is connected, and hence $V\le E+1$.
Since the building is contractible, the quotient is a finite
classifying space for $G_L$. Thus
\[
 F\left(1-\frac3{q_{\min}+1}\right)
 \le F-E+V=\chi(G_L)\le F+1.
\]
This argument allows type permutations and identifications in
chamber boundaries. Proposition~\ref{prop:inputs} gives
$\chi(G_L)=N_L-m+1$, so $F=(1+o(1))N_L$ and, more explicitly,
for all sufficiently large $L$,
\[
 F\le(1+6e^{-\kappa L})N_L.
\]

Collapsing a maximal tree in the quotient one-skeleton gives
a presentation with $F$ relators of length at most three and
\[
 g=E-V+1\le E\le\frac{3F}{q_{\min}+1}=o(N_L)
\]
generators, in particular at most $2N_L$ for all sufficiently
large $L$.

By Theorem~\ref{quarter:displacement}, with the exponent $k$ fixed
above, there are a constant $C_0$ depending only on $m,d$ and a point $x\in\Delta$
such that every canonical generator satisfies
\[
 d(x,s_i x)\le C_0L^k.
\]
Here the hyperbolicity constant of a CAT($-1$) space is absolute.
The finite list of possible compact triangular chamber shapes
gives a uniform comparison between the building metric and its
edge-path metric. Indeed, the edge graph of each cocompact Coxeter
tessellation of an apartment is quasi-isometric to the hyperbolic
plane. Taking the maximum of the comparison constants over the
finite list of types makes them independent of thickness and type.
Choose a vertex $v$ at bounded distance from $x$.
For each $i$, join $v$ to $s_iv$ by an edge path in a common
apartment of length at most $C_1L^k+C_2$, with constants
independent of $\Delta$ and its thickness. These paths project
to based loops representing the canonical generators in the
quotient. Collapsing the maximal tree does not increase their
word lengths. Hence their total length in the resulting
triangular presentation is $O(L^k)$, which is at most $B_L$
for all sufficiently large $L$.

This contradicts Theorem~\ref{quarter:entropy}
with $\varepsilon_L=6e^{-\kappa L}$. All events used above
were chosen before any target or finite-index subgroup was selected,
so the conclusion is simultaneous over all of them.
\end{proof}

\section{Cohomological and metric obstructions}\label{sec:dimension}\label{sec:flats}

The standard subcritical random-group properties give geometric
exclusions without any restriction on the number of chamber types.
We first recall a useful consequence of apartment cohomology.

\begin{lemma}\label{lem:apartment}
Let $X$ be an $n$-dimensional locally finite contractible polyhedral
complex containing a subcomplex $A$ which is an oriented
$n$-manifold without boundary. If $\Gamma$ acts freely and
cocompactly on $X$, then $H^n_c(X;\Z)\ne0$ and
$\cdim_{\Z}\Gamma=n$.
\end{lemma}

\begin{proof}
The sum of coherently oriented top-dimensional cells of $A$ is
a locally finite cellular cycle $z_A$. An $n$-cochain supported
on one such cell, with value $1$ on it, pairs to $1$ with $z_A$.
It is a cocycle and cannot be a compactly supported coboundary,
since such coboundaries pair to zero with $z_A$. Hence
$H_c^n(X;\Z)\ne0$. Subdivide equivariantly if necessary to work
without inversions. The cellular resolution of the free action
identifies $H_c^n(X;\Z)$ with $H^n(\Gamma;\Z\Gamma)$, since
there are finitely many cell orbits. The same resolution gives
$\cdim_{\Z}\Gamma\leq n$, proving equality.
\end{proof}

\begin{theorem}[Uniform geometric exclusions]\label{thm:allgeometric}
Fix $m\geq2$ and $0<d<1/2$ in either reduced density model.
With overwhelming probability, no finite-index subgroup of
$G_\ell$ admits a proper cocompact cellular action on any of the
following:
\begin{enumerate}
\item locally finite geometric hyperbolic buildings of dimension
$n\ne2$ ($n\geq1$), with compact Coxeter chambers;
\item positive-dimensional locally finite Euclidean buildings;
\item finite nonempty products of unbounded locally finite simplicial trees.
\end{enumerate}
All dimensions, building types, tree valencies, numbers of factors
and subgroup indices may vary with $\ell$. Thickness is not required.
\end{theorem}

\begin{proof}
On the event of Proposition~\ref{prop:inputs}, every finite-index
subgroup $H\leq G_\ell$ is torsion-free, infinite and hyperbolic,
and $\cdim_{\Z}H=2$ since its boundary is homeomorphic to that
of $G_\ell$ and the Bestvina--Mess formula~\cite{BM} applies. Thus a proper action of
$H$ is free. For a geometric hyperbolic building its apartments
are copies of $\Hyp^n$. Lemma~\ref{lem:apartment} gives
$\cdim_{\Z}H=n$ for a geometric action, hence $n=2$.
This also follows for $n\geq3$ from the apartment boundary
$S^{n-1}\subseteq\bdry X\cong\bdry H$, since
$\dim_{\rm top}\bdry H=1$ by~\cite{BM}.

\medskip\noindent\emph{Euclidean buildings and products of trees.}
The orbit quasi-isometry for a geometric action makes its target
hyperbolic. An apartment in a Euclidean building of dimension at
least two contains an isometrically embedded Euclidean plane.
A product of at least two unbounded trees contains isometrically
embedded Euclidean squares of arbitrarily large side length.
Both contradict hyperbolicity. In dimension one, the action on
a tree would give $\cdim_{\Z}H\leq1$ by its one-dimensional
cellular resolution. All conclusions hold on the same random-group
event, independently of targets and subgroup indices.
\end{proof}

The argument uses flats in the space itself and requires no
flat-closing theorem or subgroup $\Z^2$. Cocompactness cannot in
general be omitted: at $d<1/6$ the freely reduced random groups
are virtually compact special~\cite{Agol,OW}, and hyperbolic
virtually compact special groups admit proper actions on finite
products of trees~\cite[Introduction and Section~2.2]{BBF}.
The number of factors in these actions may depend on the group;
the trees need not be locally finite.

\subsection{Arbitrary Coxeter types}\label{sec:weyl}

For general abstract buildings (with their standard Davis
realizations), the relevant invariant is $\vcd(W)$, the virtual
cohomological dimension of the Weyl group $W$.

\begin{theorem}\label{thm:weyl}
In either reduced model, for fixed $m\geq2$ and $0<d<1/2$,
with overwhelming probability the following holds simultaneously:
if a finite-index subgroup of $G_\ell$ acts properly and cocompactly
on the standard Davis realization of a locally finite building of
finite-rank Coxeter type $(W,S)$, then $W$ is hyperbolic and
$\vcd(W)=2$.
\end{theorem}

\begin{proof}
The building is hyperbolic by the orbit quasi-isometry. Its convex
apartments are quasi-isometric to $W$, so $W$ is hyperbolic.
Davis--Dymara--Januszkiewicz--Meier--Okun show that a torsion-free
uniform building lattice $\Gamma$ satisfies
$\cdim_{\Z}\Gamma=\vcd(W)$ \cite[Corollary~9.4]{DDJMO}.
Pass to the type-preserving subgroup of finite index if necessary.
Since the acting group is torsion-free, its action is faithful by
properness. Its cohomological dimension is two, as in the preceding
proof, so the formula gives the result.
\end{proof}

This necessary condition concerns $\vcd(W)$, not the dimension of
the Davis complex. Indeed, if $W_0$ is a compact hyperbolic triangle
reflection group, then $W_0\times(\Z/2\Z)^k$ is hyperbolic with
virtual cohomological dimension two but has a Davis complex of
dimension $2+k$.

\section{Cubical fixed-point results}\label{sec:flag}

We use the notation $FW_n$ for the property that every action
by cubical automorphisms on any CAT$(0)$ cube complex of dimension
at most $n$ has a global fixed point. The familiar cubical
realization of buildings of type FC yields the following geometric
version; see~\cite[Sections~4.2.6 and~4.4.2]{Davis2024}.

A convex $n$-polytope $P$ is simple if exactly $n$ facets meet at
each vertex. It is flag if its facet nerve $L_P$ is flag, i.e.,
any collection of pairwise intersecting facets has nonempty total
intersection.

\begin{proposition}\label{prop:flag}
Let $\Delta$ be a geometric hyperbolic or Euclidean building of
dimension $n$ with compact simple flag Coxeter chambers. It has a
cubical subdivision $X$ preserved by all cellular building
automorphisms, which with the unit cube metric is CAT$(0)$ of
dimension $n$. Consequently $FW_n$ implies a global fixed point
for every cellular action on $\Delta$. Neither local finiteness
nor thickness is needed.
\end{proposition}

\begin{proof}
Place an equivariant center $b_F$ in each nonempty face $F$. For
faces $E\subseteq H$ of one chamber, the interval $[E,H]$ in the
face poset is Boolean, by simplicity. Its elements label the
vertices of a cube of dimension $\dim H-\dim E$. These cubes
are unions of simplices of the barycentric subdivision; the
maximal ones correspond to intervals $[v,P]$. They glue on
common faces to give a subdivision $X$.

The link at $b_F$ is the simplicial join
\begin{equation}\label{eq:linkjoin}
 \Lk_X(b_F)=L_F*R_F,
\end{equation}
where $L_F$ is the facet nerve of $F$ and $R_F$ is its normal
simplicial link in the building. Indeed, downward cube directions
at $b_F$ correspond to facets of $F$, and upward directions to
immediate cofaces. A collection of downward directions spans a
simplex exactly when the facets contain a common face $E$; a
collection of upward directions spans a simplex exactly when the
cofaces lie in a common coface $H$. These choices independently
determine a cube in the interval $[E,H]$.
The nerve $L_F$ is the link of the dual face to $F$ in $L_P$
and is therefore flag. The normal link $R_F$ is a spherical
building and is also flag; empty factors are interpreted as the
identity for joins. Thus all cubical links are flag, and the
subdivision is simply connected, so $X$ is CAT$(0)$. This
face-poset realization is the standard one of~\cite[Lemma~4.27,
Proposition~4.30 and equation~(4.24)]{Davis2024}; see
also~\cite{DavisBook,DavisFlag}.
If an action fixes a point of $X$, it preserves the open cube
containing that point. In this cube the unique vertex $b_E$ of
minimal original face dimension is fixed by the group. Thus the
original action on the building has a fixed point.
\end{proof}

\subsection{Nontriangular Fuchsian buildings}\label{sec:nontriangular}

\begin{proposition}\label{prop:squares}
Every Fuchsian building with compact Coxeter $p$-gonal chambers,
$p\geq4$, admits the invariant CAT$(0)$ square subdivision of
Proposition~\ref{prop:flag}. Consequently a group with $FW_2$
has a fixed point in every cellular action on such a building.
\end{proposition}

\begin{proof}
The facet nerve of a $p$-gon is the cycle $C_p$, which is flag
for $p\geq4$. Explicitly, insert the edge midpoints and chamber
centers, dividing each polygon into $p$ squares. The links at
original vertices are their old generalized polygons; the link at
a midpoint is $K_{2,k}$, where $k$ is the number of incident
chambers, and at a chamber center it is $C_p$. All these links
are flag. This is the square-complex structure recorded
in~\cite[Introduction]{BF}.
\end{proof}

This applies to arbitrary Coxeter angles in the nontriangular
case, including the geometry of the lattices in~\cite{NVT18,Vdo02}.
For a triangular chamber the center link is instead $C_3$;
more generally the center link is exactly $L_P$, so a nonflag
simple chamber prevents this particular cubical subdivision
from being CAT$(0)$.

\begin{theorem}\label{thm:nontriangular}
Fix $m\geq7$ and $0<d<1$. In the freely reduced model, with
overwhelming probability every cellular action of $G_\ell$
on every nontriangular Fuchsian building fixes a point. In
particular there is no free cocompact cellular action on such a
building. The chamber shapes and thicknesses may vary with $\ell$.
\end{theorem}

\begin{proof}
Apply Proposition~\ref{prop:squares} on the event $FW_2$ supplied
by Munro~\cite[Main Theorem]{Munro}. A fixed point rules out free
actions of a nontrivial group; the trivial group cannot act
cocompactly on a building containing a hyperbolic-plane apartment.
\end{proof}

\begin{theorem}[Munro]\label{thm:munron}
For every fixed $n\geq1$ there exists $M(n)$ such that, for fixed
$m\geq M(n)$ and $0<d<1$, the freely reduced random group has
$FW_n$ with overwhelming probability.
\end{theorem}

See~\cite[Theorem~1.3, arXiv version~2]{MunroN}. The conclusion
for dimension at most $n$ follows from that for dimension exactly
$n$ by taking the product with a trivially acted-on cube. For
both cited cubical theorems the independent-sampling convention
is compatible with uniform-subset sampling: take the first
$\lfloor(2m-1)^{d'\ell}\rfloor$ relators for some
$0<d'<\min\{d,1/2\}$. With overwhelming probability they are
distinct and form a uniform subset; the fixed-point properties
pass to quotients. The plain-word result of
\cite[Theorem~1.2, arXiv version~2]{MunroN} uses a different model.

\begin{corollary}\label{cor:flag}
Under the hypotheses of Theorem~\ref{thm:munron}, with
overwhelming probability every cellular action of $G_\ell$
on every geometric hyperbolic or Euclidean building of dimension
at most $n$ with compact simple flag chambers fixes a point.
\end{corollary}

\begin{proof}
Apply Proposition~\ref{prop:flag} on the single event $FW_n$.
\end{proof}

The dimension bound is fixed before $\ell\to\infty$, while the
buildings and their thicknesses can vary. The flag-chamber
condition is essential for this construction. For instance, the
simple nonsimplicial Euclidean chamber of type
$\widetilde A_2\times\widetilde A_1$ is a triangular prism and
is not flag. Right-angled buildings also admit the standard
CAT$(0)$ cubical Davis realization~\cite{DavisBook}, and the
same fixed-dimensional theorem applies to it.

\subsection{Products of trees}\label{sec:treefixed}

\begin{proposition}\label{prop:factorpres}
For fixed $m\geq2$ and $0<d<1$, in either reduced model, with
overwhelming probability every factor-preserving action on every
finite product of simplicial trees fixes a point.
\end{proposition}

\begin{proof}
Property $FA$ (Proposition~\ref{prop:inputs}) gives a fixed point
in each factor (subdividing to remove inversions if necessary). The tuple of those points is fixed by the action on the product.
\end{proof}

For background on actions on products of trees see~\cite{KV21}.
Examples of factor-preserving lattice actions on products of trees
appear in~\cite{RSV19}. If the factors may be permuted, one has the
following consequence of Theorem~\ref{thm:munron}.

\begin{corollary}\label{cor:permute}
Fix $n\geq1$, $m\geq M(n)$ and $0<d<1$ in the freely reduced
model. With overwhelming probability every cubical action on
every product of at most $n$ simplicial trees fixes a point.
\end{corollary}

\begin{proof}
A product of at most $n$ trees is a CAT$(0)$ cube complex of
dimension at most $n$, so $FW_n$ applies.
\end{proof}

For both fixed-point conclusions local finiteness of the trees is
unnecessary. For the second, passing merely to a finite-index
factor-preserving subgroup would not suffice, since $FA$ need not
pass to finite-index subgroups.

\section{Algebraic Euclidean-building actions}\label{sec:linear}

Fixed-point results for Euclidean buildings in an expander graph
model appear in~\cite{IKN}; harmonic-map superrigidity for symmetric
space and building lattices is developed in~\cite{DMV,GS}. Here
we use the linear-representation theorem of Kozma--Lubotzky to
obtain a conclusion in the freely reduced density model.

\begin{proposition}\label{prop:linear}
Fix $r\geq2$, $m\geq2$ and $0<d<1$ in the freely reduced model.
With overwhelming probability every homomorphism
$G_\ell\to\PGL_r(K)$, for any field $K$, has image of order at
most two. In particular every such algebraic action on the
Bruhat--Tits building of $\PGL_r(K)$, for $K$ a non-Archimedean
local field, has a global fixed point.
\end{proposition}

\begin{proof}
For each fixed $q$, all homomorphisms of the freely reduced
random group to $\GL_q(K)$ have image of order at most two, on
one event simultaneously for all fields~\cite[Theorem~1]{KL}.
The normalization in~\cite{KL} uses $\lfloor|S_\ell|^d\rfloor$,
with $|S_\ell|=2m(2m-1)^{\ell-1}$; their Theorem~8 requires only
$Cm^4q^6\log\ell$ independent uniform reduced relators. The
exponential sample used here contains such an initial sample and
the assertion passes to quotients. Conjugation on $M_r(K)$ embeds
$\PGL_r(K)$ in $\GL_{r^2}(K)$ in every characteristic, since the
centralizer of the full matrix algebra consists of scalars.
Apply the result with $q=r^2$. If the image is nontrivial, its
nonidentity member is an involution $g$, and the midpoint of
$[x,gx]$ is fixed in the CAT$(0)$ building.
\end{proof}

The rank is fixed in advance but the field may vary with $\ell$.
The proposition concerns actions through the indicated algebraic
group, not arbitrary actions by building automorphisms. The same
argument works for any acting quotient admitting a faithful linear
representation of a fixed bounded dimension.

\section{Finite-index subgroups and property \texorpdfstring{$FA$}{FA}}\label{sec:fa}

Dahmani--Guirardel--Przytycki ask whether, at every density, with
overwhelming probability all finite-index subgroups of a random group
have property $FA$ \cite[Question~1.7]{DGP}. The coexistence of
largeness and $FA$ at low densities was already noted by Logan
\cite[Theorem~A and the discussion preceding Corollary~1.2]{Logan}.
We record the resulting negative answer and compare it with results
for bounded index.

\begin{theorem}\label{thm:fa-negative}
For fixed $m\geq2$ and $0<d<1/6$, with overwhelming probability the
freely reduced random group $G_\ell^{\mathrm{red}}$ has $FA$ and
has a normal finite-index subgroup mapping onto $F_2$, and hence onto
$\Z$. In particular, this subgroup does not have $FA$.
\end{theorem}
\begin{proof}
By Ollivier--Wise \cite[Definition~1.1 and Theorem~10.4]{OW}, the
freely reduced random group $G=G_\ell^{\mathrm{red}}$ acts freely and cocompactly on a
CAT$(0)$ cube complex with overwhelming probability. On the event of
Proposition~\ref{prop:inputs} it is non-elementary hyperbolic, so
Agol's theorem \cite[Corollary~1.3]{Agol} implies largeness: some
finite-index subgroup $H$ admits an epimorphism $\phi:H\to F_2$.
Its normal core $K=\bigcap_{g\in G}gHg^{-1}$ has finite index in $G$,
and $[F_2:\phi(K)]\leq[H:K]$. Thus $\phi(K)$ is free of rank at
least two by Nielsen--Schreier, giving $K\twoheadrightarrow F_2$.
The resulting epimorphism onto $\Z$ defines an action by translations
on the simplicial line without fixed points. The ambient group has
$FA$ by Proposition~\ref{prop:inputs}.
\end{proof}

\begin{lemma}\label{lem:bounded-index-fa}
If $G$ has $FW_N$ and $[G:H]\leq N$, then $H$ has property $FA$.
\end{lemma}
\begin{proof}
For an action of $H$ on a simplicial tree $T$ without inversions,
consider the coinduced space
\[
 X=\{f:G\to T: f(hx)=h f(x)\text{ for }h\in H,\ x\in G\}.
\]
Representatives for $H\backslash G$ identify $X$ with the product of
$[G:H]$ copies of $T$. The left action $(g\cdot f)(x)=f(xg)$ is
cubical: it permutes the factors and applies tree automorphisms in
each coordinate. Hence $FW_N$ gives a $G$-fixed point $f$. For any
$h\in H$, we have $h f(1)=f(h)=(h\cdot f)(1)=f(1)$. Thus $H$ fixes
a point of $T$ and, since there are no inversions, a vertex.
\end{proof}

\begin{corollary}\label{cor:bounded-index-fa}
For each fixed $N\geq1$ there is $M(N)$ such that, for $m\geq M(N)$
and $0<d<1$, with overwhelming probability every subgroup of
$G_\ell^{\mathrm{red}}$ of index at most $N$ has $FA$.
\end{corollary}
\begin{proof}
Apply Munro's $FW_N$ theorem (Theorem~\ref{thm:munron}) and the
preceding lemma on the same probability event for every such subgroup.
\end{proof}

The dependence $m\geq M(N)$ matters: this does not establish a
statement simultaneously for all indices when $m$ is fixed. For
infinite abelianizations we can nevertheless dispense with the
additional restriction on $m$.

\begin{corollary}\label{cor:virtual-indices}
Fix $m\geq2$ and $0<d<1$ in the freely reduced model. For each fixed
$N$, with overwhelming probability every subgroup of index at most
$N$ has finite abelianization. For $0<d<1/6$, the least indices of
subgroups mapping onto $\Z$ and onto $F_2$ are finite with overwhelming
probability and tend to infinity in probability, also when these
minima are taken over normal subgroups.
\end{corollary}
\begin{proof}
Suppose $H\leq G$ has index $k\leq N$ and $\chi:H\twoheadrightarrow\Z$.
Coinduce the one-dimensional rational character $\lambda(h)=2^{\chi(h)}$:
\[
 V=\{f:G\to\mathbb Q: f(hx)=\lambda(h)f(x)
             \text{ for }h\in H,\ x\in G\},\qquad
 (\rho(g)f)(x)=f(xg).
\]
Representatives for $H\backslash G$ identify $V$ with $\mathbb Q^k$. If $\chi(h)=1$ and
$f(1)=1$, then $(\rho(h)^t f)(1)=2^t$, so $\rho:G\to\GL_k(\mathbb Q)$
has infinite image. Adding a trivial summand gives an infinite-image
representation into $\GL_N(\mathbb Q)$, contradicting the uniform
linear-representation theorem of Kozma--Lubotzky \cite[Theorems~1 and~8]{KL}.
For fixed $m,N$, their Theorem~8 requires only $O(\log\ell)$
independent freely reduced relators, so our sample contains a sufficient
initial subpresentation. This excludes every such
$H$ on a single overwhelming-probability event. By finite generation,
absence of an epimorphism onto $\Z$ implies finite abelianization.
Since $F_2$ maps onto $\Z$, the same index lower bound applies to
free quotients. The existence of normal finite-index subgroups with
both quotients at $d<1/6$ follows from Theorem~\ref{thm:fa-negative}.
With the convention that a minimum over the empty family is $+\infty$,
these observations prove the claimed divergence in probability.
\end{proof}

This does not give a rate for the index minima, nor does it exclude
arbitrary fixed-point-free tree actions by low-index subgroups:
such actions need not yield infinite abelianization.

At higher densities the entire finite-index question has a positive
answer through property $(T)$. The classical threshold $d>1/3$ is
from the work of \v{Z}uk and Kotowski--Kotowski \cite{KK}. The following
stronger statement uses the explicitly versioned theorem of Oppenheim.

\begin{corollary}\label{cor:hereditary-fa-quarter}\label{cor:hereditary-fa}
For fixed $m\geq2$ and $1/4<d<1$, in either reduced relator model,
with overwhelming probability every finite-index subgroup has property
$(T)$ and therefore $FA$. The relator length may tend to infinity
through all positive integers.
\end{corollary}
\begin{proof}
Oppenheim \cite[Theorem~1.1, version~3]{Opp26} proves property $(T)$
for uniform subsets of cyclically reduced relators at density $d'>1/4$
along all integer lengths. Choose $1/4<d'<\min(d,1/2)$ and set
$N'=\lfloor(2m-1)^{d'\ell}\rfloor$. In the cyclically reduced model,
the first $N'$ independent relators are distinct with probability
tending to one, since their collision probability is
$O((2m-1)^{(2d'-1)\ell})$. Conditional on distinctness they give a
uniform subset, as in the cited theorem. In the freely reduced model,
retain the first $N'$ cyclically reduced sampled relators. These have
the same independent uniform distribution; there are enough of them
with probability tending to one because cyclically reduced words form
a uniformly positive proportion of freely reduced words and $d'<d$.
In either case property $(T)$ passes from the selected-sample group
to its quotient defined by the full sample, then to every finite-index
subgroup. No conclusion is asserted at $d=1/4$.
\end{proof}

\section{The few-relator model}\label{sec:few}

We now fix $m\geq2$ and $r\geq1$, and choose $r$ independent relators in
$F_m=F(a_1,\ldots,a_m)$. In the ordinary few-relator model they are
uniform either among cyclically reduced words of length at most $\ell$,
among cyclically reduced words of length exactly $\ell$, or among freely
reduced words of length exactly $\ell$. Write $G_\ell$ for the quotient
and let $\ell\to\infty$. In Ol'shanskii's prescribed-length model the
lengths $\ell_1,\ldots,\ell_r$ need not be comparable; only
$\ell_*:=\min_j\ell_j$ tends to infinity \cite{KS08,Olsh}. Our geometric
results below concern the three ordinary conventions, and the homology
results also hold for arbitrary prescribed lengths. These are fixed-relator
count models, rather than the density model with $d=0$.

\begin{lemma}\label{lem:few-transfer}
An asymptotically almost sure (a.a.s.) group property in the common-cutoff
cyclic model, including a numerical estimate parametrized by $\ell$,
holds a.a.s. in both common-exact-length models with the same parameter.
\end{lemma}
\begin{proof}
Put $b=2m-1$. There are $b^n+O(1)$ cyclically reduced words of length $n$.
Thus, in the cutoff model, the event that all $r$ lengths are $\ell-2j_i$
for any fixed nonnegative integers $j_i$ has limiting probability
$\prod_i(b-1)b^{-2j_i-1}>0$. Conditioning on it preserves a.a.s.
assertions. This gives the cyclic exact-length case when all $j_i=0$.
For a freely reduced word $uvu^{-1}$ with cyclically reduced core $v$,
conditional on $j=|u|$, the core is uniform at length $\ell-2j$:
each core has $(2m-2)b^{j-1}$ admissible conjugators when $j\geq1$ and
one when $j=0$. The same count gives $\Prob(j\geq C)\leq A_m b^{-C}$,
uniformly in $\ell$. The independent cores, conditional on their lengths,
have exactly the distributions considered above. Apply the cutoff
assertion for each of the finitely many vectors with $j_i\leq C$ and
then let $C\to\infty$. Cyclic reduction does not change the group.
\end{proof}

\begin{proposition}\label{prop:few-inputs}
In each ordinary convention, a.a.s. $G_\ell$ is torsion-free, one-ended,
word-hyperbolic, with an aspherical standard presentation,
$\cdim_{\mathbb Z}G_\ell=2$ and $\chi(G_\ell)=1-m+r$. It is properly
and cocompactly cubulated, virtually compact special and linear, and
some normal finite-index subgroup surjects onto $F_2$. Moreover,
\begin{equation}\label{eq:few-mackay}
 2-\frac{5\log\log\ell}{\log\ell}
 \leq \Confdim(\bdry G_\ell)
 \leq 2+\frac{2\log\log\ell}{\log\ell}.
\end{equation}
\end{proposition}
\begin{proof}
Generic one-endedness, torsion-freeness and hyperbolicity in the cutoff
model are recalled in \cite[Definition~1.2 and Theorem~B(1)]{KS05}.
For every fixed $\lambda>0$ the relators generically satisfy
$C'(\lambda)$, with no proper powers or cyclic or inverse duplicates
\cite[Definition~4.3 and Theorem~4.5]{KS05}; see also
\cite[Section~2.1]{KKW}. For sufficiently small $\lambda$ this gives an
aspherical presentation complex, hence $\cdim_{\mathbb Z}G_\ell\leq2$
and the Euler characteristic formula. The dimension is exactly two
by one-endedness and the Stallings--Swan theorem \cite{Swan}. Wise's
cubulation theorem \cite[Theorem~1.2]{Wise} and Agol's virtual specialness
theorem \cite[Theorem~1.1 and Corollary~1.3]{Agol} give the cubulation,
linearity and largeness assertions. The restriction of a surjection
from a finite-index subgroup to $F_2$ to its normal core has finite-index
image in $F_2$, a free group of rank at least two. Composing with a free
quotient gives the normal-subgroup assertion and, in particular, failure
of $(T)$. Inequality \eqref{eq:few-mackay} is Mackay's estimate in
\cite[Definition~1.2 and Theorem~1.5]{Mackay}. Apply
Lemma~\ref{lem:few-transfer} for the two exact-length conventions;
conjugating relators also preserves asphericity of the presentation.
\end{proof}

\begin{theorem}\label{thm:few-gap}
For every thick, locally finite hyperbolic building $\Delta$ with compact
triangular chambers,
\begin{equation}\label{eq:few-gap}
 \Confdim(\bdry\Delta)\geq 1+\frac{9\log2}{\log511}
 =2+\varepsilon_0,\qquad \varepsilon_0>0.
\end{equation}
\end{theorem}
\begin{proof}
The reflection generators of the Weyl group $W$ form a set $S$ of size
three. By Feit--Higman all pairwise Coxeter exponents belong to
$\{2,3,4,6,8\}$; the type-dependent panel thicknesses are $q_s+1$, with
$q_s\geq2$ \cite{BV,FH}. Let $a_n$ count geodesic words of length $n$ in
$S$. An alternating word in two distinct letters $s,t$ of length nine
is not geodesic: it contains an alternating word of length $m_{st}+1$,
which shortens by a braid relation and cancellation. After a nonempty
geodesic prefix there are $2^9$ continuations of length nine with no
consecutive equal letters, of which at least one is such a forbidden
alternating word. Consequently $a_{n+9}\leq511a_n$ for $n\geq1$.
The exponential growth exponent $e(W)$ is thus at most $(\log511)/9$.

For $w=s_1\cdots s_k$ reduced, let $q_w=\prod_jq_{s_j}$ and let
$e_{\boldsymbol q}(W)$ be the growth exponent for the weight $\log q_w$,
i.e. the limsup of $t^{-1}\log\#\{w:q_w\leq e^t\}$. Since
$q_w\geq2^{|w|}$, we have $e_{\boldsymbol q}(W)\leq e(W)/\log2$.
The Davis realization is quasi-isometric to the geometric realization
by comparison of the finitely many compact chamber cell types. The
apartment boundary is a circle of conformal dimension one. The
building lower bound \cite[Theorem~5.8]{LN} therefore yields
\[
 \Confdim(\bdry\Delta)\geq1+e_{\boldsymbol q}(W)^{-1}
 \geq1+\frac{\log2}{e(W)}\geq1+\frac{9\log2}{\log511}.
\]
Since $511<2^9$, this is strictly greater than two, uniformly in
all triangular types and thicknesses.
\end{proof}

\begin{theorem}\label{thm:few-geometric}
In the ordinary few-relator model, a.a.s. no finite-index subgroup
of $G_\ell$ acts properly and cocompactly on any of the following:
\begin{enumerate}
\item locally finite geometric hyperbolic buildings of dimension
$n\geq1$, $n\ne2$, with compact Coxeter chambers;
\item positive-dimensional locally finite Euclidean buildings, or
finite nonempty products of unbounded locally finite trees;
\item thick, locally finite hyperbolic buildings with compact triangular
chambers.
\end{enumerate}
All subgroup indices and building data may vary with $\ell$. In
particular, $G_\ell$ is not abstractly commensurable with any uniform
lattice on these spaces. For a proper cocompact action on a standard
Davis realization the necessary conditions are that $W$ is word-hyperbolic
and $\vcd(W)=2$.
\end{theorem}
\begin{proof}
On the event of Proposition~\ref{prop:few-inputs}, every finite-index
subgroup has cohomological dimension two, is torsion-free and is
quasi-isometric to $G_\ell$. The apartment-cycle argument forces the
geometric hyperbolic dimension to be two; an action on a tree would
give cohomological dimension at most one. Flats exclude Euclidean
buildings of rank at least two and products of at least two unbounded
trees. The Davis-realization statement follows from the virtual
cohomological dimension formula \cite[Corollary~9.4]{DDJMO} and the
isometric embedding of apartments. For triangular buildings a geometric
action would imply
\[
 2+\varepsilon_0\leq\Confdim(\bdry\Delta)=\Confdim(\bdry G_\ell)
 \leq2+2\frac{\log\log\ell}{\log\ell},
\]
contrary to \eqref{eq:few-mackay} for large $\ell$. These arguments
hold simultaneously on the event already specified. Abstract
commensurability would produce such an action of a finite-index
subgroup.
\end{proof}

\begin{corollary}\label{cor:few-bourdon}
A.a.s. an ordinary few-relator group is not quasi-isometric to any
member of a fixed finite collection of Bourdon buildings $I_{p,q}$,
where $p\geq5$, $q\geq3$. In particular, it is not abstractly
commensurable with a uniform lattice on such a building.
\end{corollary}
\begin{proof}
The building $I_{p,q}$ has right-angled regular $p$-gons and $q$ chambers
at each panel. Bourdon's formula \cite[Theorem~1.1]{Bou97}, with an
Ahlfors-regular minimizing metric \cite{BP99}, gives
\[
 \Confdim(\bdry I_{p,q})=1+
 \frac{\log(q-1)}{\operatorname{arccosh}((p-2)/2)}.
\]
Equality with two would imply $p-2=k+k^{-1}$ for the integer $k=q-1\geq2$,
which is impossible. The conformal dimension of each fixed target is
therefore separated from two, while \eqref{eq:few-mackay} converges to
two. This argument does not give a uniform gap as $p,q$ vary:
taking $p=k+2$, $q=k+1$ with $k\to\infty$ gives values tending to two.
\end{proof}

If $r<m$, the presentation has positive deficiency and there is always
an epimorphism $\chi:G_\ell\to\mathbb Z$. Translation on a line then
precludes $FA$ and every $FW_n$ ($n\geq1$), and gives an action on a
product of trees without a fixed point. Acting through
$g\mapsto[\operatorname{diag}(p^{\chi(g)},1)]$ in
$\PGL_2(\mathbb Q_p)$ for a prime $p$ also gives unbounded orbits on the
Bruhat--Tits tree. For $r\geq m$, the homological results below prove
finite abelianization but do not imply these fixed-point properties.

\section{First homology and finite-index subgroups in the few-relator model}
\label{sec:few-homology}

Let now $R_j$ be independent freely reduced words of prescribed lengths
$\ell_j$ and set $F=F_m$, $N=\langle\!\langle R_1,\ldots,R_r\rangle\!\rangle_F$,
$G_{\boldsymbol\ell}=F/N$. The limits below require only
$\ell_*=\min_j\ell_j\to\infty$. We use finite-quotient equidistribution
\cite[Theorem~5]{Wilkes}: images of uniform freely reduced words in a
finite quotient tend to uniform, except for a possible period-two
obstruction, in which case the limit is uniform on the appropriate
coset of an index-two subgroup according to the length parity.

\begin{proposition}\label{prop:few-betti}
A.a.s. $b_1(G_{\boldsymbol\ell})=\max\{m-r,0\}$. The same conclusion
holds for cyclically reduced prescribed lengths and all ordinary
conventions.
\end{proposition}
\begin{proof}
Let $E$ be the $r\times m$ exponent-sum matrix and put
$s=\min(m,r)$, $t=\max(m,r)$. For every fixed odd prime $p$, the rows of
$E\bmod p$ tend jointly to independent uniform vectors of
$\mathbb F_p^m$, by equidistribution on the odd-order quotient. Thus
\[
 \limsup_{\ell_*\to\infty}\Prob(\operatorname{rank}_{\mathbb Q}E<s)
 \leq 1-\prod_{i=0}^{s-1}(1-p^{i-t}),
\]
since rank deficiency over $\mathbb Q$ implies deficiency modulo $p$.
Let $p\to\infty$ and use $b_1=m-\operatorname{rank}_{\mathbb Q}E$.
Conditioning on all words being cyclically reduced has probability
bounded away from zero since $r$ is fixed. Averaging over lengths handles
the cutoff convention, where the minimum length tends to infinity in
probability. The same transfers will be used below.
\end{proof}

\begin{theorem}\label{thm:few-bounded-index}
If $r\geq m$, then for every fixed integer $B\geq1$, a.a.s. every
subgroup of index at most $B$ in $G_{\boldsymbol\ell}$ has finite
abelianization. This holds for either reduced prescribed-length model
and all ordinary conventions.
\end{theorem}
\begin{proof}
Fix a normal subgroup $K\triangleleft F$ with finite quotient $J=F/K$.
For an odd prime $p\nmid |J|$ put $A_p=K/[K,K]K^p$. As an $\mathbb F_pJ$
module it is the first homology of the corresponding regular cover of
the $m$-petalled rose. Splitting the augmented cellular sequence by
Maschke's theorem gives
\begin{equation}\label{eq:few-schreier-module}
 A_p\cong\mathbb F_p\oplus(\mathbb F_pJ)^{m-1},\qquad
 D:=\dim_{\mathbb F_p}A_p=1+|J|(m-1).
\end{equation}
In particular, $m$ module generators suffice. For an independent uniform
$m$-tuple $(v_i)$ in $A_p$, generation fails with probability at most
$D/p$: form the matrix with columns $jv_i$ for $j\in J$. A $D$-minor
nonzero at a generating tuple is a nonzero polynomial of degree at most
$D$ in the $mD$ coordinates; the elementary finite-field polynomial
zero bound proves the estimate.

Consider the finite quotient $Q_p=F/[K,K]K^p$, an extension of $J$ by
$A_p$. Conditional on $N\subseteq K$ (equivalently, every $R_j\in K$),
the images of the independent relators in $Q_p$ remain independent and
are each conditioned to lie in $A_p$. If the walk is aperiodic these
conditional distributions converge to uniform on $A_p$. If the walk
has period two, the odd-order group $A_p$ is contained in its even
coset subgroup; an odd-length relator makes the conditioning event
impossible, while for even lengths conditioning again yields uniform
limits. Consequently the first $m$ relator images asymptotically
generate $A_p$ as a module with conditional probability at least $1-D/p$.
Since the image of $N$ in $A_p$ spans their $J$-orbits along with those
of the remaining relators, generation implies $H_1(K/N;\mathbb F_p)=0$,
and hence $H_1(K/N;\mathbb Q)=0$. Thus
\[
 \limsup_{\ell_*\to\infty}\Prob\bigl(N\subseteq K,\,
 H_1(K/N;\mathbb Q)\ne0\bigr)\leq D/p.
\]
There are only finitely many normal subgroups $K$ of index at most
$B!$ in $F$. Sum this bound for $p>B!$ and let $p\to\infty$ after the
length limit. All normal subgroups of index at most $B!$ of the quotient
have finite abelianization a.a.s. If a subgroup of index at most $B$
had infinite abelianization, its normal core, of index at most $B!$,
would also: the restriction of an epimorphism onto $\mathbb Z$ has
finite-index image. This proves the assertion for freely reduced
prescribed lengths; the conditioning and averaging used in the preceding
proposition complete the other cases. This improves the bounded-index result of Wilkes
\cite[Theorem~9]{Wilkes}, where the sufficient number of relators
depends on the index bound. Here, once $r\geq m$, the same number
of relators suffices for every fixed index bound $B$. This threshold
is sharp: for $r<m$ even the whole group has infinite abelianization.
\end{proof}

\begin{corollary}\label{cor:few-indices}
For $r\geq m$ in the ordinary few-relator model the least indices of
subgroups surjecting onto $\mathbb Z$ and onto $F_2$ are finite a.a.s.
and tend to infinity in probability; the same is true for normal
subgroups.
\end{corollary}
\begin{proof}
Existence follows from Proposition~\ref{prop:few-inputs}; divergence
follows from Theorem~\ref{thm:few-bounded-index}. For arbitrary prescribed
lengths divergence still holds if absent minima are taken as $+\infty$.
\end{proof}

\begin{proposition}\label{prop:few-cyclic-three}
For any fixed epimorphism $\pi:F_m\to\mathbb Z/3\mathbb Z$, the
probability that $\pi$ descends to $G_{\boldsymbol\ell}$ tends to
$3^{-r}$ in the freely reduced and cyclically reduced prescribed-length
models, and in all ordinary conventions. Hence the positive-density
conclusion that every complex representation has image of order at
most two does not hold a.a.s.
\end{proposition}
\begin{proof}
Equidistribution on the odd-order quotient implies that each relator
has trivial image with probability tending to $1/3$. For cyclic words,
use the walk on quotient value and last letter, as in
\cite[Lemmas~1--4]{Wilkes}: it is irreducible and aperiodic on this
quotient, with uniform stationary distribution. For a fixed initial
letter the restriction excluding its inverse as final letter preserves
the limiting uniform quotient distribution. Independence proves the
limit $3^{-r}$, also after averaging over cutoff lengths. Compose the
resulting quotient with a faithful character into $\mathbb C^*$ to
obtain a representation of image order three.
\end{proof}

\section*{Acknowledgements}
We used ChatGPT for literature search and editing.
\vspace{\baselineskip}

\end{document}